\pdfoutput=1
\documentclass{scrartcl}
\usepackage{amsmath,amsthm,amssymb,amscd}
\usepackage{ifpdf,extpfeil}
\usepackage[scr=boondoxo]{mathalpha}
\usepackage{eucal}
\usepackage{longtable}
\usepackage[abbrev,nobysame,lite]{amsrefs}
\usepackage[dvipsnames]{xcolor}
\usepackage[T1]{fontenc}
\usepackage{lmodern}
\usepackage[inline,shortlabels]{enumitem}
\usepackage{microtype}
\usepackage{hyperref}
\usepackage{float}
\usepackage{tikz}

\allowdisplaybreaks[1]

\makeatletter
\DeclareOldFontCommand{\rm}{\normalfont\rmfamily}{\mathrm}
\DeclareOldFontCommand{\sf}{\normalfont\sffamily}{\mathsf}
\DeclareOldFontCommand{\bf}{\normalfont\bfseries}{\mathbf}
\DeclareOldFontCommand{\it}{\normalfont\itshape}{\mathit}

\DeclareFontFamily{U}{BOONDOX-calo}{\skewchar\font=45 }
\DeclareFontShape{U}{BOONDOX-calo}{m}{n}{
  <-> s*[1.05] BOONDOX-r-calo}{}
\DeclareFontShape{U}{BOONDOX-calo}{b}{n}{
  <-> s*[1.05] BOONDOX-b-calo}{}
\DeclareMathAlphabet{\mathcalboondox}{U}{BOONDOX-calo}{m}{n}
\SetMathAlphabet{\mathcalboondox}{bold}{U}{BOONDOX-calo}{b}{n}
\DeclareMathAlphabet{\mathbcalboondox}{U}{BOONDOX-calo}{b}{n}

\newtheorem{thm}{Theorem}[section]
\newtheorem{lemma}[thm]{Lemma}
\newtheorem{prop}[thm]{Proposition}
\newtheorem{cor}[thm]{Corollary}

\newtheorem{thmabc}{Theorem}

\newtheorem{corabc}[thmabc]{Corollary}

\theoremstyle{definition}

\newtheorem{rem}[thm]{Remark}
\newtheorem{question}[thm]{Question}

\numberwithin{equation}{section}
\allowdisplaybreaks[1]

\renewcommand{\le}{\leqslant}
\renewcommand{\ge}{\geqslant}
\renewcommand{\leq}{\le}
\renewcommand{\geq}{\ge}

\def\emph{}
\DeclareTextFontCommand{\bfemph}{\bfseries}
\DeclareTextFontCommand{\itemph}{\itshape}
\def\emph{\bfemph}

\newextarrow{\xbigtoto}{{20}{20}{20}{20}}
{\bigRelbar\bigRelbar{\bigtwoarrowsleft\rightarrow\rightarrow}}

\makeatletter
\def\blankfootnote{\xdef\@thefnmark{}\@footnotetext}

\newcommand*{\textlabel}[2]{%
  \edef\@currentlabel{#1}
  \phantomsection
  #1\label{#2}
}
\makeatother

\DeclareMathOperator{\V}{V}
\DeclareMathOperator{\E}{E}

\DeclareMathOperator{\Nbh}{N}

\DeclareMathOperator{\scatter}{sc}

\DeclareMathOperator{\pathpar}{pp}

\DeclareMathOperator{\compcnt}{c}
\DeclareMathOperator{\bouncnt}{d}

\DeclareMathOperator{\Path}{P}
\DeclareMathOperator{\Complete}{K}

\newcommand{\card}[1]{\lvert#1\rvert}

\newcommand{\FF}{\mathbf{F}}

\newcommand{\ZZ}{\mathbf{Z}}

\ifpdf
  \hypersetup{pdftitle={On the degree of the class-counting polynomial of a graph},
    pdfauthor={Angela Carnevale, Lucrezia Prosperi, and Tobias Rossmann}
  }
\fi

\title{On the degree of the class-counting polynomial of a graph}

\author{Angela Carnevale \and Lucrezia Prosperi \and Tobias Rossmann}

\date{}

\begin{document}
\thispagestyle{empty}

\maketitle

\thispagestyle{empty}
\begin{abstract}
  A graphical group $G(R)$ is determined by two pieces of data:
  a graph~$G$ and a commutative ring $R$.
  The class-counting polynomial of $G$ is the
  univariate polynomial which, when evaluated at a prime power $q$,
  enumerates the conjugacy classes of the graphical
  group $G(\FF_q)$ over the finite field $\FF_q$.

  Up to a simple shift, the degree of this polynomial is given by an
  invariant~$\eta(G)$. It was previously
  unknown whether the latter is related to known graph
  invariants in the literature.
  In this note, we show that $\eta(G)$ is in fact a
  truncated version of the so-called scattering number of $G$. As a
  consequence, we conclude that computing the degree of the class-counting
  polynomial of a graph is NP-hard.
  We also study the behaviour of $\eta(G)$ under natural graph-theoretic
  operations.
\end{abstract}

\blankfootnote{\noindent{\itshape 2020 Mathematics Subject Classification.}
   05C31, 05C25, 68Q17, 20E45, 05A15

}

\section{Introduction}

All graphs in this article are finite, simple, and undirected.
Let $G = (V,E)$ be a graph on $n$ vertices and with $m$~edges.
As usual, we also write $V = \V(G)$ and $E = \E(G)$.

\paragraph{Class-counting polynomials and $\eta$.}
For a (not necessarily proper) subset $U\subset V$, let $\compcnt_G(U)$ denote
the number of connected 
components of the induced subgraph $G[U]$ of~$G$ with vertex set $U$.
Let $\Nbh_G[U]$ be the closed neighbourhood of $U$, consisting of all
vertices from $U$ and all vertices adjacent to some vertex in $U$.
Define the boundary of $U$ to be $\Nbh_G[U] \setminus U$ and let $\bouncnt_G(U) = \card{\Nbh_G[U]\setminus U}$.
Following \cite[\S 1.4]{csp}, the \emph{class-counting polynomial} of $G$ is
\begin{equation}
  \label{eq:class-counting-polynomial}
  f_G(X) = \sum_{U\subset V} (X-1)^{\card{U}} X^{m+\compcnt_G(U) - \card{\Nbh_G[U]}}.
\end{equation}

As in \cite[\S 7]{csp}, define
\[
  \eta(G) = \max(\compcnt_G(U) - \bouncnt_G(U) : U\subset V).
\]
Hence, $f_G(X)$ has degree $m + \eta(G)$.

\paragraph{Group-theoretic relevance.}
The polynomials $f_G(X)$ are of group-theoretic interest.
Indeed, given a commutative ring~$R$, one can attach a \textit{graphical group}
$G(R)$ to $G$ and $R$.
The group $G(R)$ has $R^{n+m}$ as its underlying set, it is nilpotent of
class at most $2$, and its commutator structure reflects adjacency
in $G$.
We refer to \cite[\S 3.4]{cico} and \cite[\S 2]{csp} for constructions of
$G(R)$.

It was shown in  \cite[Cor.\ 1.3]{cico} that if $q = p^f > 1$ is a power of a
prime $p$, then the number of conjugacy classes
$\operatorname{k}(G(\FF_q))$ of the finite $p$-group $G(\FF_q)$ is
given by a (rational) polynomial in $q$.
In \cite[Cor.\ B]{csp}, this polynomial was determined explicitly:
$\operatorname{k}(G(\FF_q)) = f_G(q)$.
It was also shown in \cite[Prop.\ D]{csp} that enumerating the conjugacy
classes of $G(\FF_q)$ according to their sizes (which are always powers of
$q$) is NP-hard.
However, the following question remained open in \cite{csp}.

\begin{question}[{\cite[Question 1.9]{csp}}]
  \label{qu:NP_hard}
  Is computing $f_G(X)$ NP-hard?
\end{question}

\paragraph{NP-hardness.}
Our first main result answers Question~\ref{qu:NP_hard}.

\begin{thmabc}
  \label{thm:NP_hard}
  Computing $\eta(G)$ is NP-hard.
  Hence, computing $f_G(X)$ is NP-hard too.
\end{thmabc}

\begin{rem}
  In particular, computing the bivariate rational function
  $W_G^-(X,T)$ from~\cite{cico} is NP-hard too; cf.\ \cite[\S 8.3]{csp}.
  It would thus appear that Theorem~\ref{thm:NP_hard} provides the first
  proved \textit{lower bound} for the difficulty of symbolically computing
  univariate local zeta functions attached to algebraic counting problems.
\end{rem}

\paragraph{Scattering numbers.}
In \cite[Rmk~7.2]{csp}, the third author expressed that while $\eta(G)$ is
reminiscent of known graph-theoretic invariants, he was unaware of previous
investigations of this invariant in the literature.
The key observation of the present paper, and the basis of
Theorem~\ref{thm:NP_hard},
is that $\eta(G)$ is in fact a truncated variant of a known invariant:
Jung's~\cite{Jung78} \emph{scattering number} defined as
\[
  \scatter(G) = \max( \compcnt_G(V\setminus S) - \card{S} : S\subset V
  \text{ with }
  \compcnt_G(V\setminus S) \not= 1) \in \ZZ.
\]

\begin{thmabc}
  \label{thm:scatter}
  Let $G$ be a graph on at least one vertex.
  Then
  \[
    \eta(G) = \max(\scatter(G), 1).
  \]
\end{thmabc}

\begin{rem} \label{rem: convention_complete}
  We note that in the literature, the condition
  ``$\compcnt_G(V\setminus S) \not= 1$'' in the definition of $\scatter(G)$ is
  frequently replaced by the variant ``$\compcnt_G(V\setminus S) \ge 2$''.
  The latter condition rules out the case $V = S$.
  The two variants only differ for complete graphs; our convention yields
  $\scatter(\Complete _n) = -n$ for $n\ge 1$.
\end{rem}

\paragraph{Vitorino's recent work.}
Our proofs of Theorems~\ref{thm:NP_hard}--\ref{thm:scatter} rely
crucially on the recent thesis of Dinis Vitorino~\cite{Vit26} and a result due
to Matteo Cavaleri included in \cite{csp}.
Following \cite[\S 2.2.1]{Vit26}, let
\[
  \scatter_0(G) = \max\bigl( \compcnt_G(V\setminus S) - \card{S} : S\subset V\bigr) \in \ZZ.
\]
Vitorino denotes $\scatter_0(G)$  by $s_0(G)$ and $\scatter(G)$ by $s_{\not= 1}(G)$.

\begin{thm}[{\cite{Vit26}}]
  \label{thm:scatter0}
  Let $G$ be a graph on at least one vertex.
  Then
  \[
    \scatter_0(G) = \max(1, \scatter(G)).
  \]
\end{thm}
\begin{proof}
  If $G$ consists of just one vertex, then $\scatter(G) = -1$ and
  $\scatter_0(G) = 1$.
  Suppose that~$G$ has at least two vertices.
  If $G$ is connected, then the claim follows from \cite[Prop.\ 2.10]{Vit26}.
  On the other hand, if $G$ is disconnected, then the claim follows from
  \cite[Obs.\ 2.6]{Vit26}.
\end{proof}

\begin{proof}[Proof of Theorem~\ref{thm:scatter}]
  Write $G = (V,E)$.
  For $U\subset V$, we have $\bouncnt_G(U) \le \card {V} - \card{U}$ whence
  \begin{equation}
    \label{eq:theta}
    \compcnt_G(U) - \bouncnt_G(U) \ge \compcnt_G(U) + \card{U} - \card{V}.
    \tag{$\clubsuit$}
  \end{equation}
  Recall that $U \subset V$ is a \emph{dominating set} of $G$ if and only if
  $\Nbh_G[U] = V$.
  Hence, equality holds in \eqref{eq:theta} if and only if $U$ is a dominating
  set of $G$.
  By \cite[Prop.\ 7.5(i)]{csp}, which is due to Matteo Cavaleri, $\eta(G)$ is
  the common maximum of both the left-hand side and also of the right-hand
  side of \eqref{eq:theta}.
  Hence,
  \[
    \eta(G) =
    \max\bigl(\compcnt_G(U) + \card{U} - \card{V} : U\subset V \bigr) =
    \max\bigl(\compcnt_G(U) - \card{V\setminus U} : U\subset V \bigr) =
    \scatter_0(G)
  \]
  whence the claim follows from Theorem~\ref{thm:scatter0}.
\end{proof}

Given a graph $G = (V,E)$, let $\tilde G$ be the graph obtained from $G$ by
attaching a pendant to each vertex of $G$.
Let $\alpha(G)$ denote the independence number of $G$.

\begin{thm}[{Cf.\ \cite[Lemma\ 3.1]{Vit26}}]
  \label{thm:alpha}
  Let $G$ have at least two vertices.
  Then $\alpha(G) = \scatter(\tilde G)$.
\end{thm}
\begin{rem}
  Strictly speaking, \cite[Lemma\ 3.1]{Vit26} only covers the case that $G$ in
  Theorem~\ref{thm:alpha} is connected, but the argument easily extends to the
  general case.
  The assumption that~$G$ has at least two
  vertices is needed since $\alpha(\mathrm K_1) = 1$, but
  $\scatter(\tilde{\mathrm K}_1) = \scatter(\mathrm K_2) = -2$.
\end{rem}

Vitorino~\cite[\S 2.3.2]{Vit26} identified a gap in an earlier published
result~\cite{ZLH02} claiming that deciding whether $\scatter(G) \le \ell$ is
coNP-complete for each $\ell \in \ZZ$.
This is repaired in \cite[\S 3.1.2]{Vit26}.
For our purposes, it suffices to note that Theorem~\ref{thm:alpha} immediately
implies Theorem~\ref{thm:NP_hard}.

\begin{proof}[Proof of Theorem~\ref{thm:NP_hard}]
  Let $G$ have at least two vertices.
  Since $\alpha(G) \ge 1$, together with Theorem~\ref{thm:scatter}, Theorem~\ref{thm:alpha}
  yields that $\eta(\tilde G) = \alpha(G)$ whence Theorem~\ref{thm:NP_hard}
  follows immediately from well-known results on independence numbers
  \cite[\S A1.2, {[GT20]}]{GJ79}.
\end{proof}

\paragraph{Corona products.}
We can naturally extend Theorem~\ref{thm:alpha} and its consequence pertaining
to $\eta$.
Let $G$ and $H$ be graphs, each on at least one vertex.
Recall that the \emph{corona product} $G \circ H$
is obtained by taking one copy of $G$ and $\card{\V(G)}$ copies of $H$, one for
each vertex of $\V(G)$, and joining
each vertex $v$ of $G$ to every vertex in the $v$th copy of $H$.

\begin{thmabc}
\label{thm:eta_corona}
Let $G$ and $H$ be graphs, each on at least one vertex. Then
\[
\eta(G\circ H)
=
\begin{cases}
\alpha(G), & \text{if }\eta(H)=1,\\
\card{\V(G)}(\eta(H)-1), & \text{if }\eta(H)\ge2.
\end{cases}
\]
\end{thmabc}

Note that if $H$ consists of just one vertex, then $G\circ H$ is the graph $\tilde G$
from Theorem~\ref{thm:alpha}.

\paragraph{Path partitions and mottling graphs.}
Let $G = (V,E)$ be a graph.
Recall that a \emph{linear forest} is a forest whose connected components are
path graphs.
(Here, isolated vertices are paths of length zero.)
The \emph{path partition number} $\pathpar(G)$ of $G$ is the least number of
connected components among all linear forests of the form $(V,L)$ for
$L\subset E$.

To the authors' knowledge, Ore~\cite{Ore61} was the first to study what we now
call path partition numbers of graphs.
Note that a graph $G$ satisfies $\pathpar(G) = 1$ if and only if $G$ admits a
Hamiltonian path.
Such graphs are also called \emph{traceable}.
It is well known (see~\cite[A1.3]{GJ79}) that deciding whether a graph
contains a Hamiltonian path is NP-complete.
This decision problem remains NP-complete for many classes
of graphs such as planar, cubic, and $3$-connected graphs or bipartite graphs.
Thus, computing path partition numbers is NP-hard in these cases.
On the other hand, path partition numbers can be computed in linear time for
trees \cite[Thm~1]{FranzblauRaychaudhuri2002} and
cographs (using \cite[Thm~4]{EtaCographs} and \cite[\S 3.4]{Corneil85}) and, more generally, in polynomial time
for various classes of graphs
\cite{SrikantRangan1993,ArikatiRangan1990,CorneilDaltonHabib2013}.

\begin{prop}[{\cite[p.131]{Jung78}}]
  \label{prop:pp_geq_scatter}
  Let $G$ be a graph.
  Then $\pathpar(G)\ge \max(1,\scatter(G))$.
\end{prop}

Theorem~\ref{thm:scatter} thus yields the following.

\begin{cor}
  \label{cor:eta_vs_pathpar}
  $\eta(G) \le \pathpar(G)$.
  \qed
\end{cor}

Li and Wu~\cite[\S 3.1.2]{LiWu2015} call a graph $G$ \emph{mottling}
if equality holds in Proposition~\ref{prop:pp_geq_scatter}.
Equivalently, $G$ is mottling if and only if $\eta(G) = \pathpar(G)$.
Various classes of graphs are known to be mottling, e.g.\
forests~\cite[Thm~4.1]{Jung78} and cographs~\cite[Thm~4.5]{Jung78}.
(The \itemph{$D^*$-graphs} in \cite{Jung78} are precisely cographs.)
Hence, for such graphs $G$,
we have $\eta(G) = \pathpar(G)$, with consequences for the complexity of
computing $\eta$.
In particular, $\eta(G)$ can be computed in linear time for forests and cographs.
For general graphs, the gap between $\eta(G)$ and~$\pathpar(G)$ can be
arbitrarily large; cf.\ \cite[Obs.\ 2.14]{Vit26}.

Theorem~\ref{thm:scatter} all but reduces the study of $\eta(G)$ to that of
scattering numbers.
The edge case of graphs $G$ which satisfy $\eta(G) = 1$ or, equivalently,
$\scatter(G) \le 1$, is thus of particular interest.
Corollary~\ref{cor:eta_vs_pathpar} yields the following.

\begin{corabc}\label{cor:traceable}
  If $G$ is traceable, then $\eta(G) = 1$.
  \qed
\end{corabc}

Thanks to Corollary~\ref{cor:traceable}, sufficient conditions for
traceability provide us with families of graphs $G$ for which $\eta(G) = 1$.
For instance, recall that $\alpha(G)$ denotes the independence number of $G$.
Further let $\kappa(G)$ denote the vertex connectivity of $G$.
A result of Chv{\'a}tal and
Erd{\H{o}}s \cite[Thm~2]{ChvatalErdos1972} shows that $G$ is traceable
whenever $\alpha(G)\le \kappa(G)+1$.
Moreover, a direct corollary of a result due to Dirac~\cite[Thm~3]{Dirac1952}
shows that $G$ is traceable whenever $\delta(G)\ge (\card{\V(G)}-1)/2$, where
$\delta(G)$ is the minimum degree of $G$.

\begin{rem}
  Using \cite[Thm~3.7]{Vit26}, which relies on \cite[Thm~9]{KV23},
  \cite[Prop.\  2.10]{Vit26}, and Theorem~\ref{thm:scatter},
  we find that deciding whether $\eta(G) = 1$ is coNP-complete for connected
  bipartite graphs.
  Equivalently, deciding $\eta(G) \ge 2$ is NP-complete for the same
  graphs.
\end{rem}

\section{Graph operations}
In this section, we explore how $\eta(G)$ behaves under some
operations such as edge removal, graph complementation for trees, and join of
graphs. We say that $S\subset V$ with $\compcnt_G(V \setminus S)\not= 1$ is a
\emph{scattering set} for $G$ if $\scatter(G)=\compcnt_G(V\setminus S)-\card{S}$.
Note that $V$ is a scattering set for $G$ if and only if $G$ is complete.

\begin{lemma}[{\cite[Lemma~4.3]{ZW01}}]
  \label{lem:scatter_indep_bound}
  Let $G$ be a non-complete graph on $n$ vertices.
  Then \[\scatter(G) \geq 2\alpha(G) - n.\]
\end{lemma}

Let us remark that in a non-complete graph $G$, the independence number
$\alpha(G)$ is at least $2$ and thus $\scatter(G)\geq 4-n$. This bound will be
useful in the proof of the following.

\begin{prop}\label{prop:eta-edge-deletion}
Let $G=(V,E)$ be a non-complete graph. Let $e\in E$.
Then
\[ \scatter(G)\leq\scatter(G\setminus e)\leq\scatter(G)+1. \]
\end{prop}

\begin{proof}
  The first inequality follows by \cite[Lemma 3.2]{ZLH02}.

  Let $G$ have $n$ vertices.
  Let $H=G\setminus e$.
  Clearly, $\V(H)=\V(G)=V$.
  For any $U\subset V$, we have $\compcnt_H(U) \leq \compcnt_G(U) +1$.
  Let $S$ be a scattering set
  for $H$.
  Since $G$ (hence $H$) is non-complete, $V \not= S$ and hence
  $\compcnt_H(V\setminus S) \ge \compcnt_G(V\setminus S) \ge 1$.

  If $\compcnt_G(V\setminus S) \geq 2$, then
  \[ \scatter(H) = \compcnt_H(V \setminus S) - \card{S} \leq
    \compcnt_G(V \setminus S) +1 -\card{S} \leq \scatter(G) +1. \] We
  may therefore assume that $\compcnt_G(V\setminus S) = 1$ whence
  $\compcnt_H(V\setminus S) \in \{ 1, 2\}$.  Since $S$ is a scattering
  set for $H$, we have $\compcnt_H(V\setminus S) = 2$ and $\card{V \setminus S} \geq 2$. Moreover $e$ is a
  bridge in $G[V\setminus S]$. If $\card{V \setminus S} = 2$, then
  $\card{S} = n-2$ and $\scatter(H) = 2 - (n-2) = 4-n$. Since the
  independence number of a non-complete graph is at least 2, it
  follows from Lemma \ref{lem:scatter_indep_bound} that
  $\scatter(H)\leq \scatter(G)+1$.  Let us assume that
  $\card{V \setminus S} \geq 3$.  Then a vertex $x$ on $e$ is a cut
  vertex of $G[V\setminus S]$.  Let us define $S' = S \cup
  \{x\}$. Then
  $\compcnt_G(V\setminus S') \geq 2 = \compcnt_H(V\setminus S)$ and
  $\card{S'} = \card{S} +1$. Thus
\[
  \scatter(G) \geq \compcnt_G(V\setminus S')- \card{S'} \geq
  \compcnt_H(V\setminus S) - \card{S} -1 = \scatter(H) -1,
\]
which completes the proof.
\end{proof}

\begin{cor}\label{cor:eta-bridge}
  Let $G=(V,E)$ be a connected graph and let $e\in E$.

  \begin{enumerate}[(i)]
  \item\label{cor:eta-bridge1}
    $\eta(G)\leq\eta(G\setminus e)\leq\eta(G)+1$.
  \item\label{cor:eta-bridge2}
    Suppose that $e$ is a bridge of $G$.
      Let $G_1$ and $G_2$ be the connected components of $G\setminus e$. Then
      $\eta(G_1)+\eta(G_2)-1 \leq \eta(G) \leq \eta(G_1)+\eta(G_2)$.
    \end{enumerate}
\end{cor}
\begin{proof}
  \quad
  \begin{enumerate}
  \item If $G$ is complete, then the claim follows by inspection.
    Suppose that $G$ is non-complete.
    By Proposition~\ref{prop:eta-edge-deletion} and Theorem~\ref{thm:scatter},
    we obtain
    \[
      \eta(G) = \max(\scatter(G), 1) \le \max(\scatter(G\setminus e),1) =
      \eta(G\setminus e) \le \max(\scatter(G)+1,1).
    \]
    Clearly, $\max(\scatter(G)+1,1) \leq \max(\scatter(G),1)+1 = \eta(G) + 1$.
  \item
    By additivity of $\eta$ under disjoint unions (see \cite[\S 7.1]{csp}),
    $\eta(G\setminus e)=\eta(G_1)+\eta(G_2)$.
    Applying \ref{cor:eta-bridge1} twice, we obtain
    $\eta(G_1) + \eta(G_2)  = \eta(G\setminus e) \le \eta(G) + 1$
    and $\eta(G) \le \eta(G\setminus e) = \eta(G_1) + \eta(G_2)$.
    \qedhere
  \end{enumerate}
\end{proof}

\subsection{Tree complements}
Let $G=(V,E)$ be a graph. We recall that the complement $\overline{G}$ of
$G$ is the graph with vertex set $V$, where two distinct vertices
$u,v\in V$ are adjacent in $\overline{G}$ if and only if
$\{u,v\}\notin E$.
Let $\Path_n$ denote the path graph on $n$ vertices.
The star graph on $n$ vertices is $\Complete_{1,n-1}$.

\begin{prop}
  \label{prop:eta_tree_complement}
Let $T$ be a tree on $n \ge 1$ vertices. Then
\[
\eta(\overline{T})=
\begin{cases}
2, & \text{if } T \text{ is isomorphic to } \Path_2,\Path_3, \text{or to }
\Complete_{1,n-1}\text{ for }n\geq 4,\\
1, & \text{otherwise.}
\end{cases}
\]
\end{prop}

Our proof of Proposition~\ref{prop:eta_tree_complement} relies on the following.

\begin{lemma}[{\cite[Lemma 4.9]{ComplementTrees}}]
  \label{lem:star_complement}
  Let $T$ be a tree on $n\geq 4$ vertices.
  Suppose that $T$ is not a star graph.
  Then $\overline{T}$ is traceable.
\end{lemma}

\begin{proof}[Proof of Proposition~\ref{prop:eta_tree_complement}]
  Suppose that $n\le 3$ so
  that $T\cong \Path_n$.
  Let $\oplus$ denote the disjoint union of graphs.
  Clearly, $\bar \Path_1\cong \Complete_1$,
  $\bar \Path_2 \cong \Complete_1\oplus \Complete_1$, and
  $\bar \Path_3 \cong \Path_2\oplus \Complete_1$.
  As $\eta$ is additive with respect to $\oplus$ (see \cite[\S 7.1]{csp}) and
  $\eta(\Complete_1)=\eta(\Path_2)=1$, we obtain
  $\eta(\bar \Path_1)=1$
  and $ \eta(\bar \Path_2)=\eta(\bar \Path_3)=2$.
  Let $n\ge 4$.
  If $T \cong \Complete_{1,n-1}$, then $\overline{T}\cong \Complete_{n-1}\oplus \Complete_1$.
  Since $\eta(\Complete_{n-1})=\eta(\Complete_1)=1$ by \cite[Ex.\ 1.3]{csp}, we obtain $\eta(\overline{T})
  =
  \eta(\Complete_{n-1})+\eta(\Complete_1)
  =
  2$.
  Let $T\not\cong \Complete_{1,n-1}$.
  Combining Lemma~\ref{lem:star_complement} and Corollary~\ref{cor:traceable},
  we obtain $\eta(\overline{T})=1$.
\end{proof}

\subsection{Join of graphs}
The join operation has been studied in \cite[\S 5]{csp} at the level of
the associated class-counting polynomial. 
We recall that for two vertex-disjoint graphs $G$ and $H$, the join
$G\vee H$ is obtained from the disjoint union $G\oplus H$ by adding all edges between
$\V(G)$ and $\V(H)$.

\begin{prop}[{\cite[Corollary 5.5]{csp}}] \label{prop: PolyJoin}
  Let $G$ and $H$ be graphs on $n_G, n_H$ vertices and with $m_G, m_H$ edges, respectively. Then the class-counting polynomial of the join $G\vee H$, defined in Equation \eqref{eq:class-counting-polynomial}, is
  \[
  \begin{aligned}
   f_{G \vee H}(X)
   ={}& X^{m_G+m_H+n_G n_H} \\
   &+ X^{m_H+(n_G-1)n_H}
   \bigl(f_G(X)-X^{m_G}\bigr) \\
   &+ X^{m_G+n_G(n_H-1)}
   \bigl(f_H(X)-X^{m_H}\bigr) \\
   &+ X^{m_G+m_H+(n_G-1)(n_H-1)}
   (X^{n_G}-1)(X^{n_H}-1).
\end{aligned}
\]
\end{prop}

We recall that if $m$ is the number of edges of the graph $G$, then $f_G(X)$
has degree $m + \eta(G)$.
This degree is positive if and only if $G$ contains at least one vertex.

\begin{cor}\label{thm:EtaJoin}
  Let $G$ and $H$ be two graphs, both on at least one vertex.
  Then
\[
\eta(G\vee H)
=
\max(
1,
\eta(G)-\card{\V(H)},
\eta(H)-\card{\V(G)}
).
\]
\end{cor}

\begin{proof}
  By Equation~\eqref{eq:class-counting-polynomial} and since $\deg(f_G(X))>m_G$, the leading coefficient of $f_G(X)-X^{m_G}$ is positive, and similarly for $f_H(X)-X^{m_H}$. The corollary
  follows by studying the degree of the polynomial in
  Proposition~\ref{prop: PolyJoin}, together with the fact that
  $m_{G \vee H} = m_G + m_H + n_G n_H$.
\end{proof}

\section{Proof of Theorem~\ref{thm:eta_corona}}
Let $G$ and $H$ be graphs, each on at least one vertex. 
For  $v\in \V(G)$, we denote by $H_v$ the copy of
$H$ associated with the vertex $v$.
A subset $U\subset \V(G)$ is said to be \emph{$\eta$-optimal} for $G$ if
$\eta(G)=\compcnt_G(U)-\bouncnt_G(U)$. We first  describe the structure of an $\eta$-optimal set for $G\circ H$.

\begin{lemma}
\label{lem: optimal_then_dominating}
Let $U\subset \V(G)$ be $\eta$-optimal for $G$. Then $U$ is a dominating set of $G$.
\end{lemma}

\begin{proof}
  The proof follows directly from the proof of \cite[Prop.~7.5(i)]{csp}.
\end{proof}

\begin{lemma}
\label{lem:corona_HvDominating and upper bound}
Let $U\subset \V(G\circ H)$ be $\eta$-optimal. Let $A=\V(G)\setminus (U\cap \V(G))$. For  $v\in \V(G)$, let $U_v=U\cap \V(H_v)$.
Then:
\begin{enumerate}[(i)]
  \item \label{item:first} For every $v\in A$, the set $U_v$ is dominating in $H_v$.
  \item \label{item:second} $\eta(G\circ H) \leq \compcnt_G(\V(G)\setminus A)+(\eta(H)-1)\card{A}$.
\end{enumerate} 
\end{lemma}

\begin{proof}
  \quad
  \begin{enumerate}
  \item
     Since $U$ is $\eta$-optimal for $G\circ H$, it is dominating in
    $G\circ H$ by Lemma~\ref{lem: optimal_then_dominating}.
    Let $v\in A$  and let $x \in \V(H_v)\setminus U_v$. Since $U$ is dominating
    in $G\circ H$, the vertex $x$ belongs to $\Nbh_{G\circ H}[U]$, and the
    only neighbour of $x$ in $G$ is $v$, which does not belong to $U$.
    This implies that $x$    has a neighbour in $U_v$, and hence $U_v$ is a dominating set of $H_v$.
  \item
    Let $U\subset \V(G\circ H)$ be $\eta$-optimal for $G\circ H$.
    Then 
    \[\compcnt_{G\circ H}(U)
      =
      \compcnt_G(U \cap \V(G))
      +
      \sum_{v\in A}\compcnt_{H_v}(U_v).\]
    
    By Lemma~\ref{lem: optimal_then_dominating} $U$ is dominating in $G\circ H$. By \ref{item:first}, for 
    $v\in A$, the set $U_v$ is dominating in $H_v$.
    Hence,
    \begin{align*}
      \bouncnt_{G\circ H}(U) &= \card{\V(G\circ H)\setminus U}\\
                             &= \card{\V(G) \setminus (U\cap \V(G))} + \sum_{v \in \V(G)}\card{\V(H_v) \setminus U_v}\\
                             &= \card{A} + \sum_{v\in A} \bouncnt_{H_v}(U_v) + \sum_{v\in \V(G)\setminus A}\card{\V(H_v) \setminus U_v}.
    \end{align*}

    Consequently,
    \[
      \begin{aligned}
        \compcnt_{G\circ H}(U)-\bouncnt_{G\circ H}(U)
        &=
        \compcnt_G(\V(G)\setminus A)-\card{A} +
        \sum_{v\in A}
        \left(
          \compcnt_{H_v}(U_v)
          -\bouncnt_{H_v}(U_v)
        \right) \\
        &\quad - \sum_{\substack{v\in \V(G)\setminus A}}
        \card{\V(H_v)\setminus U_v}.
      \end{aligned}
    \]
    Since $\compcnt_{H_v}(U_v) - \bouncnt_{H_v}(U_v) \leq \eta(H)$ and $\displaystyle\sum_{v\in \V(G)\setminus A}
    \card{\V(H_v)\setminus U_v}
    \ge 0$,
    it follows that
    \begin{align*}
      \eta(G\circ H) =
    \compcnt_{G\circ H}(U)-\bouncnt_{G\circ H}(U)
        &\le
        \compcnt_G(\V(G)\setminus A)-\card{A}
        +\card{A}\eta(H)
        \\
        &=
        \compcnt_G(\V(G)\setminus A)
        +
          (\eta(H)-1)\card{A}. \qedhere
    \end{align*}
  \end{enumerate}
\end{proof}

\begin{lemma}
\label{lem:corona_lower_bound}
Let $A\subset \V(G)$. Then
\[
\eta(G\circ H)
\ge
\compcnt_G(\V(G)\setminus A)+(\eta(H)-1)\card{A}.
\]
\end{lemma}

\begin{proof}
Let $W\subset \V(H)$ be $\eta$-optimal for $H$. By Lemma~\ref{lem:
  optimal_then_dominating}, the set $W$ is dominating in $H$ so that
$\bouncnt_H(W)=\card{\V(H)\setminus W}$.

For each $v\in A$, let $W_v$ be the copy of $W$ contained in $H_v$.
Define \[U_A
=
(\V(G)\setminus A)
\cup
\bigcup_{v\in \V(G)\setminus A}\V(H_v)
\cup
\bigcup_{v\in A}W_v.\]
The set $U_A$ is dominating in $G\circ H$. Indeed, let $x\in \V(G\circ
H) \setminus U_A$. If $x\in \V(G)$, then $x\in A$ and hence $x$ is adjacent to
every vertex of $H_x$ by definition of corona product. In particular, $x$ is
adjacent to every vertex of $W_x$, which is nonempty since it is dominating in
$H_x$, then $x\in \Nbh_{G\circ H}[U_A]$. If $x \in \V(H_v)$ for some $v\in
\V(G)$, then $v\in A$ and $W_v$ is dominating in $H_v$ so $x\in
\Nbh_{H_v}[W_v]$, in particular $x\in \Nbh_{G\circ H}[U_A]$.

This implies that $\bouncnt_{G\circ H}(U_A)
=
\card{\V(G\circ H)\setminus U_A}$.
Moreover, $\V(G\circ H)\setminus U_A
=
A
\cup
\bigcup_{v\in A}
\left(
\V(H_v)\setminus W_v
\right)$,
and therefore $\bouncnt_{G\circ H}(U_A)
=
\card{A}
+
\card{A}\card{\V(H)\setminus W}$.
The connected components of $(G\circ H)[U_A]$ are the components arising from
$G[\V(G)\setminus A]$, together with the components
of $H_v[W_v]$ for $v\in A$. This means that $\compcnt_{G\circ H}(U_A)
=
\compcnt_G(\V(G)\setminus A)
+
\card{A}\compcnt_H(W).$
Hence,
\[
\begin{aligned}
\compcnt_{G\circ H}(U_A)-\bouncnt_{G\circ H}(U_A)
&=
\compcnt_G(\V(G)\setminus A)
+
\card{A}\compcnt_H(W)
\\
&\quad-
\card{A}
-
\card{A}\card{V(H)\setminus W}
\\
&=
\compcnt_G(\V(G)\setminus A)
+
\card{A}
\left(
\eta(H)-1
\right).
\end{aligned}
\]
Therefore, $\eta(G\circ H)
\ge
\compcnt_G(\V(G)\setminus A)
+
(\eta(H)-1)\card{A}$.
\end{proof}

\begin{cor}
\label{cor:eta_corona}
For graphs $G$ and $H$, each on at least one vertex, we have
\[
\eta(G\circ H)
=
\max(\compcnt_G(\V(G)\setminus A) +
(\eta(H)-1)\card{A}:A\subset \V(G)).
\]
\end{cor}

\begin{proof}
The proof follows directly from Lemma~\ref{lem:corona_HvDominating and upper bound} and Lemma~\ref{lem:corona_lower_bound}.
\end{proof}

Recall that  $\alpha(G)$ is the independence number of  $G$. Clearly, 
\begin{align}
  \label{eq:independence_number}
\alpha(G)=\max(\compcnt_{G}(U) : U \subset \V(G)).
\end{align}
\begin{proof}[Proof of Theorem \ref{thm:eta_corona}]
Let us assume first that $\eta(H)=1$. By
Corollary~\ref{cor:eta_corona}, $\eta(G\circ H)
=
\displaystyle \max(\compcnt_G(\V(G)\setminus A):A\subset \V(G))=\alpha(G)$.
Suppose now that $\eta(H)\ge2$, and let $t=\eta(H)-1\ge1$.

For $A\subset \V(G)$, let $W=\V(G)\setminus A$.
Then
\[
\begin{aligned}
\compcnt_G(\V(G)\setminus A)+t\card{A}
&=
\compcnt_G(W)+t(\card{\V(G)}-\card{W})
\\
&=
t\card{\V(G)}+\compcnt_G(W)-t\card{W}.
\end{aligned}
\]
Since $\compcnt_G(W)\le\card{W}$ and $t\ge1$,
we have $\compcnt_G(W)-t\card{W}
\le
(1-t)\card{W}
\le0$.
Thus $\compcnt_G(\V(G)\setminus A)+t\card{A}\le t \card{\V(G)}$.
Equality holds for $A=\V(G)$. Therefore $\eta(G\circ H)
=
t\card{\V(G)}
=
\card{\V(G)}(\eta(H)-1)$, which completes the proof.
\end{proof}

\phantomsection
\addcontentsline{toc}{section}{Acknowledgements}
\subsection*{Acknowledgements}

All authors of this article were supported by
Taighde Éireann – Research Ireland via grant number 22/FFP-P/11449.

\subsection*{AI Declaration}

The authors used ChatGPT and Claude for literature search, proofreading, and editorial assistance. The initial suggestion linking the graph invariant $\eta$ and scattering numbers was provided by ChatGPT.

{
  \def\emph{\itemph}
  \bibliographystyle{abbrv}
  \bibliography{feta}

\begin{bibdiv}
\begin{biblist}

\bib{ArikatiRangan1990}{article}{
      author={Arikati, Srinivasa~Rao},
      author={Rangan, C.~Pandu},
       title={Linear algorithm for optimal path cover problem on interval
  graphs},
        date={1990},
     journal={Information Processing Letters},
      volume={35},
      number={3},
       pages={149\ndash 153},
}

\bib{ComplementTrees}{article}{
      author={Chartrand, Gary},
      author={Nebeský, Ladislav},
      author={Zhang, Ping},
       title={Hamiltonian colorings of graphs},
        date={2005},
     journal={Discrete Applied Mathematics},
      volume={146},
       pages={257\ndash 272},
}

\bib{ChvatalErdos1972}{article}{
      author={Chv{\'a}tal, V.},
      author={Erd{\H{o}}s, P.},
       title={A note on {Hamiltonian} circuits},
        date={1972},
     journal={Discrete Mathematics},
      volume={2},
      number={2},
       pages={111\ndash 113},
}

\bib{Corneil85}{article}{
      author={Corneil, D.~G.},
      author={Perl, Y.},
      author={Stewart, L.~K.},
       title={A linear recognition algorithm for cographs},
        date={1985},
     journal={SIAM J. Comput.},
      volume={14},
      number={4},
       pages={926\ndash 934},
}

\bib{CorneilDaltonHabib2013}{article}{
      author={Corneil, Derek~G.},
      author={Dalton, Barnaby},
      author={Habib, Michel},
       title={{LDFS}-based certifying algorithm for the minimum path cover
  problem on cocomparability graphs},
        date={2013},
     journal={SIAM Journal on Computing},
      volume={42},
      number={3},
       pages={792\ndash 807},
}

\bib{Dirac1952}{article}{
      author={Dirac, G.~A.},
       title={Some theorems on abstract graphs},
        date={1952},
     journal={Proceedings of the London Mathematical Society},
      volume={2},
      number={1},
       pages={69\ndash 81},
}

\bib{FranzblauRaychaudhuri2002}{article}{
      author={Franzblau, D.~S.},
      author={Raychaudhuri, A.},
       title={Optimal {H}amiltonian completions and path covers for trees, and
  a reduction to maximum flow},
        date={2002},
     journal={The ANZIAM Journal},
      volume={44},
      number={2},
       pages={193\ndash 204},
}

\bib{GJ79}{book}{
      author={Garey, Michael~R.},
      author={Johnson, David~S.},
       title={Computers and intractability},
   publisher={W. H. Freeman and Co., San Francisco, Calif.},
        date={1979},
        note={A guide to the theory of NP-completeness},
}

\bib{Jung78}{article}{
      author={Jung, H.~A.},
       title={On a class of posets and the corresponding comparability graphs},
        date={1978},
     journal={J. Combinatorial Theory Ser. B},
      volume={24},
      number={2},
       pages={125\ndash 133},
}

\bib{KV23}{article}{
      author={Katona, Gyula~Y.},
      author={Varga, Kitti},
       title={Strengthening some complexity results on toughness of graphs},
        date={2023},
     journal={Discuss. Math. Graph Theory},
      volume={43},
      number={2},
       pages={401\ndash 419},
}

\bib{LiWu2015}{article}{
      author={Li, Peng},
      author={Wu, Yaokun},
       title={Spanning connectedness and {H}amiltonian thickness of graphs and
  interval graphs},
        date={2015},
     journal={Discrete Mathematics and Theoretical Computer Science},
      volume={16},
      number={2},
       pages={125\ndash 210},
}

\bib{EtaCographs}{article}{
      author={Lin, R.},
      author={Olariu, S.},
      author={Pruesse, G.},
       title={An optimal path cover algorithm for cographs},
        date={1995},
     journal={Computers and Mathematics with Applications},
      volume={30},
      number={8},
       pages={75\ndash 83},
}

\bib{Ore61}{article}{
      author={Ore, Oystein},
       title={Arc coverings of graphs},
        date={1961},
     journal={Ann. Mat. Pura Appl. (4)},
      volume={55},
       pages={315\ndash 321},
}

\bib{csp}{article}{
      author={Rossmann, Tobias},
       title={Enumerating conjugacy classes of graphical groups over finite
  fields},
        date={2022},
     journal={Bull. Lond. Math. Soc.},
      volume={54},
      number={5},
       pages={1923\ndash 1943},
}

\bib{cico}{article}{
      author={Rossmann, Tobias},
      author={Voll, Christopher},
       title={Groups, graphs, and hypergraphs: average sizes of kernels of
  generic matrices with support constraints},
        date={2024},
     journal={Mem. Amer. Math. Soc.},
      volume={294},
      number={1465},
       pages={v+120},
}

\bib{SrikantRangan1993}{article}{
      author={Srikant, R.},
      author={Sundaram, Ravi},
      author={Sher~Singh, Karan},
      author={Rangan, C.~Pandu},
       title={Optimal path cover problem on block graphs and bipartite
  permutation graphs},
        date={1993},
     journal={Theoretical Computer Science},
      volume={115},
      number={2},
       pages={351\ndash 357},
}

\bib{Vit26}{misc}{
      author={Vitorino, Dinis},
       title={Computing and bounding the scattering number of graphs},
        date={2026},
        note={Master's thesis, University of Waterloo. See
  \url{https://hdl.handle.net/10012/23377}},
}

\bib{ZLH02}{article}{
      author={Zhang, Shenggui},
      author={Li, Xueling},
      author={Han, Xinglou},
       title={Computing the scattering number of graphs},
        date={2002},
     journal={Int. J. Comput. Math.},
      volume={79},
      number={2},
       pages={179\ndash 187},
}

\bib{ZW01}{article}{
      author={Zhang, Shenggui},
      author={Wang, Ziguo},
       title={Scattering number in graphs},
        date={2001},
     journal={Networks},
      volume={37},
      number={2},
       pages={102\ndash 106},
}

\end{biblist}
\end{bibdiv}
  \def\emph{\bfemph}
}

\end{document}